\documentclass[11pt]{article}
\usepackage{lmodern,amsmath,amssymb,amsthm}
\usepackage[a4paper,margin=27mm]{geometry}

\newtheorem{theorem}{Theorem}
\newcommand{\Prob}{\mathbb P}
\newcommand{\E}{\mathbb E}

\begin{document}

\title{A short proof of an anticoncentration inequality\\
for sums of discrete uniform random variables}

\author{
	Maria Axenovich\thanks{Department of Mathematics, Karlsruhe Institute of Technology, Germany}
	\and
	Raphael Yuster\thanks{Department of Mathematics, University of Haifa, Haifa 3498838, Israel}
}

\date{}

\maketitle

\begin{abstract}
We give a short, self-contained proof that the sum of $\ell$ independent
random variables, each uniform on the same set of $N\ge 2$ consecutive
integers, takes any given value with probability at most
$\sqrt{8/\pi}/(N\sqrt{\ell})$. The constant $\sqrt{8/\pi}$ is best possible.
\end{abstract}

\begin{theorem}
Let $N\ge 2$ and $\ell\ge 1$ be integers, and let $X_1,\ldots,X_\ell$
be independent random variables, each uniform on $[N]=\{1,\ldots,N\}$. Then
\[
  \max_{t\in\mathbb Z}\Prob(X_1+\cdots+X_\ell=t)
  \le \frac{1}{N\sqrt{\ell}}\sqrt{\frac{8}{\pi}}.
\]
\end{theorem}

Mattner and Roos~\cite[Remark~(b)]{MR-2008} attribute this bound to
Bretagnolle~\cite{B-2004}. They prove a sharper bound that is asymptotically
optimal as $\ell\to\infty$ for each fixed $N$. We follow their Fourier
argument, using simpler estimates on both parts of the integral.

\begin{proof}
Write $S=X_1+\cdots+X_\ell$ and fix $t\in\mathbb Z$.
Conditioning on all variables except $X_1$ gives $\Prob(S=t)\le 1/N$,
which suffices for $\ell=1,2$. For $\ell=3$, the possible sums of $X_1+X_2$
have multiplicities $1,2,\ldots,N-1,N,N-1,\ldots,2,1$.
For $X_3=j$, we need $X_1+X_2=t-j$. Thus the number of triples
with sum $t$ is at most the sum of the $N$ largest
multiplicities, namely $N^2-\lfloor N^2/4\rfloor=\lceil 3N^2/4\rceil$. Hence
\[
  \Prob(S=t)\le \frac{\lceil 3N^2/4\rceil}{N^3}
  \le \frac{13}{16N}<\frac{1}{N\sqrt{3}}\sqrt{\frac{8}{\pi}}.
\]

Suppose now that $\ell\ge 4$. Let $\phi(\theta)=\E e^{i\theta X_1}$.
For every nonzero integer $k$, the integral of $e^{ik\theta}$ over
$[-\pi,\pi]$ vanishes. Since $S-t$ is an integer, we have
\[
  \frac{1}{2\pi}\int_{-\pi}^{\pi} e^{i\theta(S-t)}\,d\theta
  =\begin{cases}
    1,& S=t,\\
    0,& S\ne t.
  \end{cases}
\]
By independence, $\E e^{i\theta S}=\phi(\theta)^\ell$. Taking expectations
in the identity above and using the triangle inequality and the evenness
of $|\phi|$, we obtain
\begin{equation}\label{eq:fourier}
  \Prob(S=t)=\frac{1}{2\pi}\int_{-\pi}^{\pi}
  e^{-it\theta}\phi(\theta)^\ell\,d\theta
  \le \frac{1}{\pi}\int_0^\pi |\phi(\theta)|^\ell\,d\theta.
\end{equation}
For $0<\theta\le\pi$, the geometric sum formula and
$\sin(\theta/2)\ge\theta/\pi$ give
\begin{equation}\label{eq:far}
  |\phi(\theta)|=\left|\frac{1}{N}\sum_{j=1}^N e^{ij\theta}\right|
  =\frac{|\sin(N\theta/2)|}{N\sin(\theta/2)}
  \le\frac{\pi}{N\theta}.
\end{equation}

For $0<\theta<2\pi/N$ we use a sharper estimate. First, for $0<x<\pi$,
concavity of sine gives
\[
  \sin x-x\cos x=\int_0^x y\sin y\,dy
  \ge\frac{\sin x}{x}\int_0^x y^2\,dy=\frac{x^2\sin x}{3}.
\]
Hence $1/x-\cot x\ge x/3$. Setting $u=\theta/2$ in \eqref{eq:far}, we get
\[
\begin{aligned}
  \log|\phi(\theta)|
  &=\log\frac{\sin(Nu)}{Nu}-\log\frac{\sin u}{u}
    =\int_u^{Nu}\left(\cot x-\frac1x\right)\,dx\\
  &\le -\frac13\int_u^{Nu} x\,dx
    =-\frac{(N^2-1)\theta^2}{24}.
\end{aligned}
\]
Thus the contribution of $[0,2\pi/N]$ to the bound in \eqref{eq:fourier}
is at most
\[
  \frac{1}{\pi}\int_0^\infty e^{-\ell(N^2-1)\theta^2/24}\,d\theta
  =\sqrt{\frac{6}{\pi\ell(N^2-1)}}.
\]
For $N=2$ this covers the entire integral and gives the desired bound.
For $N\ge 3$, the contribution of $[2\pi/N,\pi]$ is at most
\[
  \frac{1}{\pi}\int_{2\pi/N}^\infty
  \left(\frac{\pi}{N\theta}\right)^\ell\,d\theta
  =\frac{1}{2^{\ell-1}N(\ell-1)}
\]
by \eqref{eq:far}. Combining the two estimates gives
\begin{equation}\label{eq:bound}
  N\sqrt{\ell}\,\Prob(S=t)
  \le \sqrt{\frac{6N^2}{\pi(N^2-1)}}
  +\frac{\sqrt{\ell}}{2^{\ell-1}(\ell-1)}
  \le \sqrt{\frac{27}{4\pi}}+\frac{1}{12}
  < \sqrt{\frac{8}{\pi}},
\end{equation}
since the two terms decrease with $N\ge 3$ and $\ell\ge 4$, respectively.
\end{proof}

\noindent\textbf{Remark.}
The constant is best possible. For $N=2$ and $\ell=2m$, let $S=X_1+\cdots+X_{2m}$. By Stirling's formula,
\[
  2\sqrt{2m}\,\Prob(S=3m)
  =2\sqrt{2m}\,\binom{2m}{m}4^{-m}
  \longrightarrow \sqrt{\frac{8}{\pi}}.
\]
More generally, the first inequality in~\eqref{eq:bound} is asymptotically
sharp as $\ell\to\infty$ for each fixed $N$, by the local central limit
theorem~\cite[Remark~(a)]{MR-2008}.

\section*{AI disclosure}
The proof was suggested to us by ChatGPT 6.2 Astra in response to our
request for a simpler proof of Lemma~3 in~\cite{AKR-2023}.

\end{document}